\documentclass[11pt,a4paper,reqno]{amsart}

\usepackage{lmodern}
\usepackage{microtype}
\usepackage{amssymb,mathtools}
\usepackage{xcolor}
\usepackage{hyperref}

\definecolor{primary}{RGB}{24,64,112}
\hypersetup{
  colorlinks=true,
  linkcolor=primary,
  citecolor=primary,
  urlcolor=primary,
  pdftitle={The slow-dispersal conjecture: A criterion involving two eigenvalues},
  pdfauthor={Yingchun Qi and Yantao Wang},
  pdfkeywords={Multispecies competition\textendash diffusion systems, spectral inequality, Neumann eigenvalues, Lyapunov functional, competitive exclusion}
}

\numberwithin{equation}{section}

\newtheorem{theorem}{Theorem}[section]
\newtheorem{lemma}[theorem]{Lemma}

\theoremstyle{remark}
\newtheorem{remark}[theorem]{Remark}

\newcommand{\R}{\mathbb{R}}

\newcommand{\Om}{\Omega}
\newcommand{\Omb}{\overline{\Omega}}

\newcommand{\ip}[2]{\langle #1, #2 \rangle}

\begin{document}

\title[Two eigenvalues and slow dispersal]{The slow-dispersal conjecture:\\
A criterion involving two eigenvalues}
\author{Yingchun Qi}
\address[Yingchun Qi]{Fuyao University of Science and Technology, Fuzhou, Fujian, China}
\email{qiyingchun@fyust.edu.cn}
\author[Yantao Wang]{Yantao Wang$^{*}$}
\address[Yantao Wang]{Northeast Normal University, Changchun, Jilin, China}
\email{ytwang4231@gmail.com}
\thanks{$^{*}$Corresponding author: Yantao Wang.}

\begin{abstract}
We prove the slow-dispersal conjecture of Dockery et al.\
for finite communities in which all but the slowest species
diffuse sufficiently rapidly.
The threshold is explicit and independent of both
the number of species and the smallest diffusion rate.
Given diffusion rates $0<d_1<\cdots<d_N$ and a nonconstant
resource $m$ with nonnegative mean on a bounded domain $\Om$,
let $\beta_1<\beta_2$ be the two smallest Neumann eigenvalues
of $-d_2\Delta-m$.
If $\beta_1+\beta_2\geq0$, every positive solution converges
uniformly to the single-species equilibrium of the slowest disperser.
To estimate the dissipation of a Lyapunov functional,
we establish a spectral inequality for nonnegative functions.
\end{abstract}

\maketitle

\section{Introduction}

We consider $N\geq2$ species that compete for a common resource $m(x)$ and differ only in their diffusion rates $0<d_1<\cdots<d_N$. In a smooth bounded connected domain $\Om\subset\R^n$, their population densities $u_i(x,t)$ satisfy
\begin{equation}\label{eq:system}
  \begin{cases}
    \displaystyle \partial_tu_i=d_i\Delta u_i+u_i(m-\sum_{j=1}^N u_j), & x\in\Om,\ t>0,\\
    \partial_\nu u_i=0, & x\in\partial\Om,\ t>0,
  \end{cases}
  \qquad i=1,\ldots,N,
\end{equation}
where  $\nu$ is the outward unit normal to $\partial\Om$. We assume that $m\in C^\sigma(\Omb)$, $0<\sigma<1$, is nonconstant and satisfies $\int_\Om m(x)\,\mathrm{d}x\geq0$. Each $u_i(\cdot,0)\in C(\Omb)$ is nonnegative and not identically zero.

% The logistic equation for species~1 has a unique positive equilibrium $\theta$~\cite[Theorem~5.2.4(1)]{LL22}, characterized by
% \begin{equation}\label{eq:theta}
%   d_1\Delta\theta+\theta(m-\theta)=0
%   \quad\text{in }\Om,
%   \qquad
%   \partial_\nu\theta=0
%   \quad\text{on }\partial\Om.
% \end{equation}
The slow-dispersal conjecture asserts that every solution of~\eqref{eq:system} satisfies
\begin{equation}\label{eq:conv}
  u_1(\cdot,t)\to\theta,\qquad
  u_i(\cdot,t)\to0\quad (2\leq i\leq N)
  \quad\text{in }C(\Omb)\text{ as }t\to\infty.
\end{equation}
By~\cite[Theorem~5.2.4(1)]{LL22},
there is a unique $\theta>0$ satisfying
\begin{equation}\label{eq:theta}
  d_1\Delta\theta+\theta(m-\theta)=0
  \quad\text{in }\Om,
  \qquad
  \partial_\nu\theta=0
  \quad\text{on }\partial\Om.
\end{equation}

Following Hastings' work~\cite{Has83} on the invasion advantage of slower dispersers, Dockery et al.~\cite{DHMP98} formulated this conjecture and proved it for $N=2$. Qi and Wang~\cite{QW26} settled the $N=3$ case. The openness theorem of Cantrell and Lam~\cite{CL21} then yields competitive exclusion for general $N$ when the diffusion rates cluster near two or three prescribed values. Yan and Lam~\cite{YL26} obtained a criterion for possibly sign-changing resources in terms of $\max_{\overline{\Om}}\theta/\min_{\overline{\Om}}\theta$ and $\max_{\overline{\Om}}(m/\theta)$. In particular,~\eqref{eq:conv} holds for arbitrary diffusion rates when $m>0$ and $\max_{\overline{\Om}} m\leq(7/4)\min_{\overline{\Om}} m$.

Lam and Lou~\cite[Theorem~1.9]{LL24} proved the conjecture
for sufficiently large $d_1$ when $m$ has positive mean.
Liang and Xu~\cite[Theorem~1.1]{LX26} proved it
for sufficiently large $d_3$, with a threshold
that may depend on $N$ and $d_1$.
The following spectral criterion yields an explicit threshold
for $d_2$ that depends only on $m$ and $\Om$.

\begin{theorem}\label{thm:main}
Let $\beta_1 <\beta_2$ denote the two smallest Neumann eigenvalues  of  $-d_2\Delta-m$. Then every solution of~\eqref{eq:system} satisfies~\eqref{eq:conv} if
\begin{equation}\label{eq:spectral}
  \beta_1+\beta_2\geq0.
\end{equation}
\end{theorem}

\begin{remark}\label{rem:explicit}
Condition~\eqref{eq:spectral} holds whenever
\begin{equation}\label{eq:explicit}
  d_2\geq\frac{2\max_{\Omb}m}{\lambda_1^+(-\Delta)},
\end{equation}
where $\lambda_1^+(-\Delta)$ is the first positive Neumann eigenvalue of $-\Delta$ on $\Om$.
\end{remark}

\begin{remark}\label{rem:scope}
Even under~\eqref{eq:explicit}, the ratio $\max_{\overline{\Om}}\theta/\min_{\overline{\Om}}\theta$ can be arbitrarily large. For example, if $\Om=(0,\pi)$ and $m(x)=\cos x$, then $\int_\Om m(x)\,\mathrm{d}x=0$ and~\eqref{eq:explicit} holds for $d_2\geq2$. Integrating $d_1\theta''\geq-(\min_{\overline{\Om}}\theta)\cos x$ twice on $[\pi/2,\pi]$ and using $\theta'(\pi)=0$, we obtain
\[
  \frac{\max_{\overline{\Om}}\theta}{\min_{\overline{\Om}}\theta}
  \geq 1+\frac{\theta(\pi/2)-\theta(\pi)}{\min_{\overline{\Om}}\theta}
  \geq 1+\frac{1}{d_1}.
\]
Thus the condition $\log(\max_{\overline{\Om}}\theta/\min_{\overline{\Om}}\theta)\leq0.56$ in~\cite[Theorem~B]{YL26} fails for $0<d_1\leq1$.
\end{remark}

\section{A spectral inequality for nonnegative functions}\label{sec:spectral}

In Section~\ref{sec:lyapunov} we apply the following inequality to the normalized densities of the faster species.
We write $\|\cdot\|_p$ for the norm in $L^p(\Om)$.
Let $B$ be a self-adjoint operator on the real Hilbert space $L^2(\Om)$, bounded below and with compact resolvent.
For $0\leq W\in L^\infty(\Om)$, let $\mathfrak b$ and $\mathfrak a$ be the bilinear forms of $B$ and $B+W$, respectively, with common form domain $\mathcal Q$.
Let $\beta_1\leq\beta_2$ denote the two lowest eigenvalues of $B$, counted with multiplicity, and $\alpha_1$ the lowest eigenvalue of $B+W$.

\begin{lemma}\label{lem:spectral-inequality}
Let $z_1,\ldots,z_k\in\mathcal Q$ be nonnegative with $\|z_i\|_2=1$, and let $a_i\geq0$ satisfy $\sum_{i=1}^k a_i=1$.
Assume $\alpha_1\geq0$ and, if $k\geq2$, $\beta_1+\beta_2\geq0$. Then
\begin{equation}\label{eq:spectral-inequality}
  \sum_{i=1}^k a_i\mathfrak b(z_i,z_i)
  +\int_\Om W\left(\sum_{i=1}^k a_i z_i\right)^2\,\mathrm{d}x
  \geq\alpha_1\sum_{i=1}^k a_i^2.
\end{equation}
\end{lemma}

\begin{proof}
Set $\rho_{ij}=\ip{z_i}{z_j}\in[0,1]$.
The vectors $z_i+z_j$ and $z_i-z_j$ are orthogonal, with $\|z_i\pm z_j\|_2^2=2(1\pm\rho_{ij})$.
If $\rho_{ij}<1$, Ky Fan's minimum principle applied to the normalized pair yields
\begin{equation}\label{eq:sandakjhdfs4fhjk4fb}
  \frac{\mathfrak b(z_i,z_i)+\mathfrak b(z_j,z_j)}2-\rho_{ij}\mathfrak b(z_i,z_j)
  \geq \frac{1-\rho_{ij}^2}2(\beta_1+\beta_2)\geq0.   
\end{equation}
% \[
%   \frac{\mathfrak b(z_i,z_i)+\mathfrak b(z_j,z_j)}2-\rho_{ij}\mathfrak b(z_i,z_j)
%   \geq \frac{1-\rho_{ij}^2}2(\beta_1+\beta_2)\geq0.
% \]
If $\rho_{ij}=1$, equality holds since $z_i=z_j$.

Using $\sum_{i=1}^k a_i=1$, $0\le \rho_{ij}\le 1$, and \eqref{eq:sandakjhdfs4fhjk4fb}, we obtain 
% the nonnegativity of $z_i$ and $W$, and \eqref{eq:sandakjhdfs4fhjk4fb}, we obtain  
\begin{equation}   \label{eq:dfkhhiogfjkh5i6nkfd}
   \sum_{i=1}^k a_i\mathfrak b(z_i,z_i)
    +\int_\Om W\left(\sum_{i=1}^k a_i z_i\right)^2\,\mathrm{d}x \geq\sum_{i,j=1}^k a_i a_j\rho_{ij}\mathfrak a(z_i,z_j).
\end{equation}

% and expanding the square, we obtain
% \begin{align*}
%   &\sum_{i=1}^k a_i\mathfrak b(z_i,z_i)
%     +\int_\Om W\left(\sum_{i=1}^k a_i z_i\right)^2\,dx\\
%   &\quad=\sum_{i,j=1}^k a_i a_j\biggl[
%     \frac{\mathfrak b(z_i,z_i)+\mathfrak b(z_j,z_j)}{2}
%     +\int_\Om Wz_i z_j\,dx\biggr]\\
%   &\quad\geq\sum_{i,j=1}^k a_i a_j\rho_{ij}\mathfrak a(z_i,z_j).
% \end{align*}
% Here we used the preceding estimate and $\rho_{ij}Wz_i z_j\leq Wz_i z_j$.

To estimate the right-hand side of \eqref{eq:dfkhhiogfjkh5i6nkfd}, we set $\Phi(x,y):=\sum_{i=1}^k a_i z_i(x)z_i(y)$.
% last sum, set $\Phi(x,y):=\sum_{i=1}^k a_i z_i(x)z_i(y)$.
 For a.e.\ $y\in\Om$,  $\Phi(\cdot,y)\in\mathcal Q$.
By the definition of $\rho_{ij}$ and the bilinearity of $\mathfrak a$, we obtain
\begin{equation}\label{eq:shkldhoi99rhfifeir}
 \sum_{i,j=1}^k a_i a_j\rho_{ij}\mathfrak a(z_i,z_j)   =\int_\Om\mathfrak a\bigl(\Phi(\cdot,y),\Phi(\cdot,y)\bigr)\,\mathrm{d}y.
\end{equation}
The   Rayleigh--Ritz principle then yields 
\begin{equation}\label{eq:dfhoidfkjgh494hikgf}
   \int_\Om\mathfrak a\bigl(\Phi(\cdot,y),\Phi(\cdot,y)\bigr)\,\mathrm{d}y \ge \alpha_1 \int_\Om\|\Phi(\cdot,y)\|_2^2\,\mathrm{d}y = \alpha_1 \sum_{i,j=1}^k a_i a_j\rho_{ij}^2\ge \alpha_1\sum_{i=1}^k a_i^2,
\end{equation}
where the last inequality follows from $\alpha_1\geq0$ and $\rho_{ii}=1$.

Combining \eqref{eq:dfkhhiogfjkh5i6nkfd}, \eqref{eq:shkldhoi99rhfifeir}, and \eqref{eq:dfhoidfkjgh494hikgf} establishes \eqref{eq:spectral-inequality}.
% \begin{align*}
%   &\sum_{i,j=1}^k a_i a_j\rho_{ij}\mathfrak a(z_i,z_j)\\
%   &\quad=\int_\Om\sum_{i,j=1}^k a_i a_j z_i(y)z_j(y)\mathfrak a(z_i,z_j)\,dy\\
%   &\quad=\int_\Om\mathfrak a\bigl(\Phi(\cdot,y),\Phi(\cdot,y)\bigr)\,dy.
% \end{align*}
% The same calculation with the $L^2$ inner product in place of $\mathfrak a$ gives
% \[
%   \int_\Om\|\Phi(\cdot,y)\|_2^2\,dy
%   =\sum_{i,j=1}^k a_i a_j\rho_{ij}^2.
% \]
% Hence, by the Rayleigh--Ritz principle,
% \begin{align*}
%   \sum_{i,j=1}^k a_i a_j\rho_{ij}\mathfrak a(z_i,z_j)
%   &\geq\alpha_1\sum_{i,j=1}^k a_i a_j\rho_{ij}^2\\
%   &\geq\alpha_1\sum_{i=1}^k a_i^2,
% \end{align*}
% where the last inequality follows from $\alpha_1\geq0$ and $\rho_{ii}=1$.
\end{proof}

\section{Lyapunov functional and energy dissipation}\label{sec:lyapunov}

Let $u=(u_1,\ldots,u_N)$ be the unique global classical solution of~\eqref{eq:system}.
The strong maximum principle and Hopf's lemma imply that $u_i>0$ on $\Omb\times(0,\infty)$.
For $t>0$, define 
\begin{equation}\label{eq:E-def}
  \mathcal E(t):=\int_\Om\theta^2H\left(1-\frac{u_1}{\theta}\right)\,\mathrm{d}x
  +\frac12\left(\sum_{i=2}^N\|u_i(\cdot,t)\|_2\right)^2,
\end{equation}
where 
\begin{equation}\label{eq:H-def}
  H(r):=\int_0^r\frac{s_+^2}{1-s}\,\mathrm{d}s
  \quad\text{for }r<1,\qquad\text{with }s_+=\max\{s,0\}.
\end{equation}
Then $H$ belongs to $C^2((-\infty,1))$, is nonnegative, and satisfies 
\begin{equation}\label{eq:dfsaoifhoergfhdioirthj}
    (1-r)H'(r)=r_+^2,\quad H''(r)\ge 0. 
\end{equation}
% with \linebreak
% $(1-r)H'(r)=r_+^2$.
Positivity and  regularity of $u$ give $\mathcal E\in C^1((0,\infty))$.

\begin{lemma}\label{prop:dissipation}
Let $\beta_1<\beta_2$ be the two lowest Neumann eigenvalues of $-d_2\Delta-m$, and $\alpha_1$ the lowest Neumann eigenvalue of $-d_2\Delta-m+\theta$.
If $\alpha_1>0$ and either $N=2$ or $\beta_1+\beta_2\geq0$, then
\begin{equation}\label{eq:E-diss}
  -\mathcal E'(t)\geq\alpha_1\sum_{i=2}^N\|u_i(\cdot,t)\|_2^2,
  \qquad t>0.
\end{equation}
\end{lemma}

\begin{proof}
In the notation of Section~\ref{sec:spectral}, take $B=-d_2\Delta-m$ with Neumann boundary conditions and $W=\theta$.
Then $\mathcal Q=H^1(\Om)$ and 
\begin{equation*}
 \mathfrak b(f,g)   =\int_\Om\bigl(d_2\nabla f\cdot\nabla g-mfg\bigr)\,\mathrm{d}x, \quad f,g\in \mathcal Q.
\end{equation*}
% so that $\mathcal Q=H^1(\Om)$. 
% For $f,g\in H^1(\Om)$, the  bilinear form corresponding to $B$ is 
% \begin{equation*}
%  \mathfrak b(f,g)   =\int_\Om\bigl(d_2\nabla f\cdot\nabla g-mfg\bigr)\,\mathrm{d}x.
% \end{equation*}
% \[
% \begin{aligned}
%   \mathfrak b(f,g)
%   &=\int_\Om\bigl(d_2\nabla f\cdot\nabla g-mfg\bigr)\,\mathrm{d}x,\\
%   \mathfrak a(f,g)
%   &=\int_\Om\bigl(d_2\nabla f\cdot\nabla g+(\theta-m)fg\bigr)\,\mathrm{d}x.
% \end{aligned}
% \]

For $t>0$, set
\[
  V:=\sum_{i=2}^N u_i,\qquad
  L:=\sum_{i=2}^N\|u_i\|_2,\qquad
  c:=1-\frac{u_1}{\theta}.
\]
By the Cauchy--Schwarz  inequality, 
\begin{equation} \label{eq:dsahdfiludoprjldks}
    V^2 \le L\sum_{i=2}^N\frac{u_i^2}{\|u_i\|_2}.
\end{equation}
Differentiating~\eqref{eq:E-def} gives
\begin{equation}\label{eq:dhafoihsgfihgfdkj12dd}
\mathcal E'(t)
  =\int_\Om\theta^2H'(c)\,\partial_t c\,\mathrm{d}x
  +L\sum_{i=2}^N\frac{\ip{\partial_t u_i}{u_i}}{\|u_i\|_2}
  =:I_1+I_2.    
\end{equation}
% \[
%   \mathcal E'(t)
%   =\int_\Om\theta^2H'(c)\,\partial_t c\,\mathrm{d}x
%   +L\sum_{i=2}^N\frac{\ip{\partial_t u_i}{u_i}}{\|u_i\|_2}
%   =:I_1+I_2.
% \]

We first estimate $I_1$. By~\eqref{eq:system} and~\eqref{eq:theta}, $c$ satisfies
\begin{equation}\label{eq:c-eq}
  \theta^2\partial_t c
  =d_1\nabla\cdot(\theta^2\nabla c)
  +\theta^2(1-c)(V-\theta c)
  \ \text{in }\Om,\quad
  \partial_\nu c=0\ \text{on }\partial\Om.
\end{equation}
Multiplying~\eqref{eq:c-eq} by $H'(c)$, integrating by parts, and using~\eqref{eq:dfsaoifhoergfhdioirthj}, we obtain
% Multiplying \eqref{eq:c-eq} with $H'(c)$, integrating the resulting system over $\Om$,  and using \eqref{eq:dfsaoifhoergfhdioirthj}, we obtain
\begin{equation}\label{eq:slow-energy}
\begin{aligned}
  I_1+d_1\int_\Om\theta^2H''(c)|\nabla c|^2\,\mathrm{d}x
  &=\int_\Om(V-\theta c)(\theta c)_+^2\,\mathrm{d}x\\
  &\leq\int_\Om(V-\theta c)V^2\,\mathrm{d}x,
\end{aligned}
\end{equation}
where the inequality follows from $V\geq0$ and the monotonicity of $s\mapsto s_+^2$.

We next estimate $I_2$. Since $d_i\geq d_2$ for $i\geq2$, testing the $i$th equation in~\eqref{eq:system} with $u_i$ gives
\begin{equation}\label{eq:fast-species}
  \ip{\partial_t u_i}{u_i}
  +\int_\Om(u_1+V)u_i^2\,\mathrm{d}x
  \leq-\mathfrak b(u_i,u_i).
\end{equation}
For the first estimate below, we sum~\eqref{eq:fast-species} with coefficients $L/\|u_i\|_2$ and use~\eqref{eq:dsahdfiludoprjldks}.
For the second, we apply Lemma~\ref{lem:spectral-inequality} to $u_i/\|u_i\|_2$ with weights $\|u_i\|_2/L$ and multiply the resulting inequality by $L^2$.
\[
\begin{aligned}
  I_2+\int_\Om(u_1+V)V^2\,\mathrm{d}x
  &\leq-L\sum_{i=2}^N\frac{\mathfrak b(u_i,u_i)}{\|u_i\|_2},\\
  \alpha_1\sum_{i=2}^N\|u_i\|_2^2-\int_\Om\theta V^2\,\mathrm{d}x
  &\leq\phantom{-}L\sum_{i=2}^N\frac{\mathfrak b(u_i,u_i)}{\|u_i\|_2}.
\end{aligned}
\]
% \[
%   I_2+\int_\Om(u_1+V)V^2\,\mathrm{d}x
%   \leq -L\sum_{i=2}^N\frac{\mathfrak b(u_i,u_i)}{\|u_i\|_2}.
% \]
% \[
%   \alpha_1\sum_{i=2}^N\|u_i\|_2^2
%   -\int_\Om\theta V^2\,\mathrm{d}x
%   \leq L\sum_{i=2}^N\frac{\mathfrak b(u_i,u_i)}{\|u_i\|_2}.
% \]
% these inequalities and using $u_1+V-\theta=V-\theta c$, we get 
The right-hand sides cancel. Using $u_1+V-\theta=V-\theta c$, we obtain
\begin{equation}\label{eq:fast-energy}
  I_2+\alpha_1\sum_{i=2}^N\|u_i\|_2^2
  \leq-\int_\Om(V-\theta c)V^2\,\mathrm{d}x.
\end{equation}

Adding~\eqref{eq:slow-energy} and~\eqref{eq:fast-energy} cancels the integrals of $(V-\theta c)V^2$.
Since $H''\geq0$, \eqref{eq:E-diss} follows.
% The terms involving $(V-\theta c)V^2$ in~\eqref{eq:slow-energy} and~\eqref{eq:fast-energy} cancel upon addition.
% Since $H''\geq0$, \eqref{eq:E-diss} follows.
\end{proof}

\section{Proof of Theorem~\ref{thm:main}}\label{sec:proof}

\begin{proof}
% Assume that $N=2$ or that~\eqref{eq:spectral} holds.
To apply Lemma~\ref{prop:dissipation}, we first verify that
the lowest Neumann eigenvalue $\alpha_1$ of
$-d_2\Delta-m+\theta$ is positive.
Let $g$ be a corresponding $L^2$-normalized eigenfunction. Testing the eigenvalue equation with $g$ and
\eqref{eq:theta} with $g^2/\theta$, we obtain
\[
  \alpha_1=(d_2-d_1)\|\nabla g\|_2^2
  +d_1\int_\Om\theta^2\left|\nabla\left(\frac g\theta\right)\right|^2\,\mathrm{d}x>0.
\]
Indeed, $g$ and $g/\theta$ cannot both be constant since $\theta$ is nonconstant.

We retain the notation $L$ and $V$ from the proof of Lemma~\ref{prop:dissipation} and set $S:=\sum_{j=1}^N u_j$.
Since $\mathcal E\geq0$, Cauchy--Schwarz and~\eqref{eq:E-diss} give
\[
  \int_1^\infty L(s)^2\,ds
  \leq(N-1)\int_1^\infty\sum_{i=2}^N\|u_i(\cdot,s)\|_2^2\,ds
  \leq\frac{N-1}{\alpha_1}\mathcal E(1)<\infty.
\]
Fix $t>2$ and $s\in[t-2,t-1]$. Set $M:=\max_{\Omb}m$. Since $S\geq0$, we have
\[
  \partial_t u_i-d_i\Delta u_i=u_i(m-S)\leq Mu_i.
\]
The comparison principle therefore gives
\[
  u_i(\cdot,t)\leq e^{M(t-s)}e^{d_i(t-s)\Delta}u_i(\cdot,s),
\]
where $e^{\tau\Delta}$ denotes the Neumann heat semigroup.
Since $1\leq t-s\leq2$, the $L^2$--$L^\infty$ smoothing estimate yields
\[
  \|u_i(\cdot,t)\|_\infty\leq C\|u_i(\cdot,s)\|_2,
  \qquad i=2,\ldots,N,
\]
with $C>0$ independent of $i$, $s$, and $t$.
Thus $\|V(\cdot,t)\|_\infty\leq C L(s)$. Squaring and integrating over $s\in[t-2,t-1]$ gives
\[
  \|V(\cdot,t)\|_\infty^2\leq C^2\int_{t-2}^{t-1}L(s)^2\,ds
  \longrightarrow0\quad\text{as }t\to\infty.
\]

Set $a:=\min_{\Omb}\theta>0$.
Given $0<\varepsilon<1$, choose $T>0$ such that $V\leq a\varepsilon$ for $t\geq T$.
Let $q_\pm$ solve
\[
  q_\pm'=a q_\pm(1\pm\varepsilon-q_\pm),\qquad
  0<q_-(T)<1<q_+(T).
\]
Since $u_1(\cdot,T)>0$ on $\Omb$, we may choose the initial values so that
\[
  q_-(T)\theta\leq u_1(\cdot,T)\leq q_+(T)\theta.
\]
Then $q_-<1<q_+$ on $[T,\infty)$ and $q_\pm(t)\to1\pm\varepsilon$.
For $q=q_\pm$,~\eqref{eq:theta} gives
\[
  (\partial_t-d_1\Delta)(q\theta)-q\theta(m-V-q\theta)
  =q\theta[(\theta-a)(q-1)+V\pm a\varepsilon].
\]
Here $\theta\geq a$ and $0\leq V\leq a\varepsilon$, so $q_-\theta$ is a subsolution and $q_+\theta$ a supersolution.
By comparison,
\[
  q_-(t)\theta\leq u_1(\cdot,t)\leq q_+(t)\theta,\qquad t\geq T.
\]
Letting $t\to\infty$ and then $\varepsilon\to 0$ proves~\eqref{eq:conv}.
\end{proof}

\end{document}